\documentclass[a4paper, 11pt]{amsart}

\usepackage{epsfig}
\usepackage{amsthm,amsfonts}
\usepackage{amssymb,graphicx,color}
\usepackage[all]{xy}
\usepackage{cancel} 
\usepackage{verbatim}
\usepackage{hyperref}
\usepackage{enumitem}

\newtheorem{innercustomthm}{Theorem}
\newenvironment{customthm}[1]
  {\renewcommand\theinnercustomthm{#1}\innercustomthm}
  {\endinnercustomthm}

\newtheorem{innercustomcor}{Corollary}
\newenvironment{customcor}[1]
  {\renewcommand\theinnercustomcor{#1}\innercustomcor}
  {\endinnercustomcor}

\newtheorem{theorem}{Theorem}[section]
\newtheorem*{theorem*}{Theorem}
\newtheorem{lemma}[theorem]{Lemma}
\newtheorem{corollary}[theorem]{Corollary}
\newtheorem{proposition}[theorem]{Proposition}
\theoremstyle{definition}
\newtheorem{definition}[theorem]{Definition}

\newtheorem{remark}[theorem]{Remark}
\theoremstyle{plain}

\newcommand{\R}{\mathbb{R}}
\newcommand{\C}{\mathbb{C}}
\newcommand{\Z}{\mathbb{Z}}
\newcommand{\Q}{\mathbb{Q}}

\newcommand{\Sp}{\mathbb{S}}
\newcommand{\PP}{\mathbb{P}}

\newcommand{\Sing}[1]{{\rm Sing}(#1)}

\begin{document}

\title[Bi-Lipschitz invariance of Brieskorn-Pham weights]
{The weights of Brieskorn-Pham singularities are abstract bi-Lipschitz invariants}
\author[A. Fernandes]{Alexandre Fernades}
\author[D. L. Medeiros]{Davi Lopes Medeiros}
\author[J. E. Sampaio]{Jos\'e Edson Sampaio}
\address{Alexandre Fernades and Jos\'e Edson Sampaio: Departamento de Matem\'atica, Universidade Federal do Cear\'a,
	      Rua Campus do Pici, s/n, Bloco 914, Pici, 60440-900,
	      Fortaleza-CE, Brazil.}
 \email{alex@mat.ufc.br}
 \email{edsonsampaio@mat.ufc.br}
 
\address{Davi Lopes Medeiros: Departamento de Matem\'atica, Instituto de Ci\^encias Matem\'aticas e de Computa\c{c}\~ao (ICMC-USP). Avenida Trabalhador São-carlense, 400, Centro, 13566-590. São Carlos, SP, Brasil}
\email{davi\_lopes90@hotmail.com and profdavilopes@gmail.com}



\thanks{The first named author was partially supported by CNPq-Brazil grant  304700/2021-5 and 405618/2023-9. The second named author was partially supported by the Serrapilheira Institute (grant number Serra– R-2110-39576) and by FAPESP (grant number FAPESP: 2024/13488-6). The third named author was partially supported by CNPq-Brazil grants 303375/2025-6 and 404611/2025-7 and by the Serrapilheira Institute (grant number Serra -- R-2110-39576).}

\begin{abstract}
We prove that all the exponents, equivalently all the weights, of a Brieskorn-Pham polynomial $z_1^{a_1}+\cdots+z_n^{a_n}$ with $a_1,\dots,a_n\geq 2$ are determined by the bi-Lipschitz type, with respect to the outer metric, of the germ at the origin of its zero set, the bi-Lipschitz homeomorphisms not necessarily being ambient. As a consequence, together with a theorem of Yoshinaga and Suzuki, for such hypersurfaces, abstract bi-Lipschitz equivalence, ambient bi-Lipschitz equivalence, and ambient topological equivalence coincide, and they hold if and only if the polynomials coincide up to a permutation of the variables. The smallest exponent and its multiplicity are detected by the tangent cone; the other exponents are detected by the scales at which the vanishing cycles of the initial form appear in small balls centred at points of the hypersurface.
\end{abstract}

\maketitle
\tableofcontents

\section{Introduction}

A {\bf Brieskorn-Pham polynomial} is a polynomial of the form
$$
f(z)=z_1^{a_1}+\cdots+z_n^{a_n},
$$
where $a_1,\dots,a_n$ are positive integers, the {\bf exponents} of $f$. It is weighted homogeneous: $f(t^{w_1}z_1,\dots,t^{w_n}z_n)=t f(z)$ for $t>0$, where $w_i=1/a_i$ are the {\bf weights} of $f$. If $n\geq 2$ and $a_1,\dots,a_n\geq 2$, then $f$ has an isolated critical point at the origin, and its zero set $V(f)$ has an isolated singular point at $0$.

The question of which invariants of a singularity are determined by its topology goes back to Zariski, who asked in 1971 whether the multiplicity of a complex analytic hypersurface is an embedded topological invariant \cite{Zariski:1971}. For Brieskorn-Pham polynomials, Yoshinaga and Suzuki proved that the embedded topological type of the germ $(V(f),0)$ determines all the exponents, provided they are $\geq 2$ \cite{YoshinagaS:1978}; for weighted homogeneous isolated singularities in $\C^3$, Saeki proved that the weights are determined by the embedded topological type \cite{Saeki:1988}. The embedding is essential: the curves $\{x^2+y^3=0\}$ and $\{x^3+y^4=0\}$ are both homeomorphic to $(\C,0)$, although their exponents are different.

In this paper, we show that, for Brieskorn-Pham hypersurfaces, the embedding can be replaced by the Lipschitz geometry of the germ of the zero set. All the bi-Lipschitz homeomorphisms between germs of sets considered here are with respect to the outer metric, i.e., the metric induced by the Euclidean metric of the ambient space, and they are not required to extend to the ambient space. Recall that the multiplicity is invariant under bi-Lipschitz homeomorphisms of complex analytic germs of dimension $1$ (see \cite{P-T, F, N-P, FernandesFS:2018}) and $2$ \cite{FernandesFS:2018}, but not in dimension $\geq3$ \cite{BirbrairFSV:2020, FernandesJS:2023}, and that for hypersurfaces the bi-Lipschitz invariance of the multiplicity is not known in general. Fernandes, Jelonek, and Sampaio proved in \cite{FernandesJS:2024} that if the zero sets of two Brieskorn-Pham polynomials with all exponents $\geq2$ are bi-Lipschitz homeomorphic, then the polynomials have the same smallest exponent (i.e., the same multiplicity) and the same number of smallest exponents. If the functions themselves are right equivalent, even topologically, then their zero sets are ambient homeomorphic, so the exponents coincide by the theorem of Yoshinaga and Suzuki; Rabelo proved the invariance of the exponents of mixed Brieskorn-Pham polynomials under bi-Lipschitz right equivalence \cite[Theorem 4.3]{Rabelo:2025}, and he also studied the outer Lipschitz geometry of the zero sets of mixed Brieskorn-Pham polynomials in $\C^2$ \cite[Section 6]{Rabelo:2025}. For rigidity results on bi-Lipschitz equivalence of weighted homogeneous function germs in the plane, see \cite{FernandesR:2013}. Our main result is:

\begin{customthm}{\ref*{thm:main}}
Let $f=z_1^{a_1}+\cdots+z_n^{a_n}$ and $g=z_1^{b_1}+\cdots+z_n^{b_n}$, $n\geq2$, with $2\leq a_1\leq\cdots\leq a_n$ and $2\leq b_1\leq\cdots\leq b_n$. If the germs $(V(f),0)$ and $(V(g),0)$ are bi-Lipschitz homeomorphic, then $a_i=b_i$ for all $i$.
\end{customthm}

The assumption that the exponents are $\geq2$ means that $V(f)$ is singular at $0$, and it cannot be removed: if $a_1=1$, then $V(f)$ is smooth, and the other exponents are arbitrary. By the Lipschitz regularity theorem \cite{BirbrairFLS:2016, Sampaio:2016}, $V(f)$ is singular at $0$ if and only if $V(g)$ is. Since the weights of $f$ are the inverses of its exponents, Theorem \ref{thm:main} says:

\begin{customcor}{\ref*{cor:weights}}
The weights of a Brieskorn-Pham polynomial whose zero set is singular at the origin are determined, up to permutation, by the bi-Lipschitz type of the germ at $0$ of its zero set.
\end{customcor}

Together with the theorem of Yoshinaga and Suzuki, Theorem \ref{thm:main} gives the following classification.

\begin{customcor}{\ref*{cor:equivalences}}
Let $f$ and $g$ be Brieskorn-Pham polynomials on $\C^n$, $n\geq 2$, with all exponents $\geq 2$. The following conditions are equivalent:
\begin{enumerate}[label=(\alph*)]
\item the germs $(V(f),0)$ and $(V(g),0)$ are bi-Lipschitz homeomorphic;
\item there is a bi-Lipschitz homeomorphism $\varphi\colon(\C^n,0)\to(\C^n,0)$ with $\varphi(V(f))=V(g)$;
\item there is a homeomorphism $\varphi\colon(\C^n,0)\to(\C^n,0)$ with $\varphi(V(f))=V(g)$;
\item $g$ is obtained from $f$ by a permutation of the variables.
\end{enumerate}
\end{customcor}

In particular, the bi-Lipschitz type of $(V(f),0)$ determines the embedded topological type of $V(f)$, the Milnor number $\mu(f)=\prod_i(a_i-1)$, the monodromy, and every other invariant which is determined by the exponents. For $n=2$, Theorem \ref{thm:main} also follows from the bi-Lipschitz classification of plane curves, since bi-Lipschitz homeomorphic germs of plane curves have the same embedded topological type \cite{F} (see also \cite{P-T, N-P}), and the embedded topological type of $\{x^a+y^b=0\}$, $a,b\geq2$, determines $\{a,b\}$ \cite{YoshinagaS:1978} (compare also \cite[Section 6]{Rabelo:2025}).

\subsection*{Outline of the proof of Theorem \ref{thm:main}}

Let $X=V(f)$, let $e_1<\cdots<e_r$ be the distinct exponents of $f$, let $m_j$ be the number of exponents equal to $e_j$, and let $n_j=m_1+\cdots+m_j$. We must show that $Exp(f)=\{(e_1,m_1),\dots,(e_r,m_r)\}$ (Definition \ref{def:Exp}) is determined by the bi-Lipschitz type of $(X,0)$.

\smallskip
\noindent{\it The first pair.} The tangent cone of $X$ at $0$ is $F_{e_1,m_1}\times\C^{n-m_1}$, where $F_{a,m}=\{z\in\C^m;\,z_1^a+\cdots+z_m^a=0\}$, and its bi-Lipschitz type is an invariant of $(X,0)$ (Theorem \ref{thm:tangent_cones}). If $m_1=1$, it is a hyperplane, and $e_1$ is its relative multiplicity (Theorem \ref{thm:relative_mult}). If $m_1\geq2$, its link is an iterated suspension of the link of $F_{e_1,m_1}$, and the first nonvanishing reduced homology group of this link determines $m_1$ and $e_1$; for $m_1\geq3$, it is computed with the Gysin sequence of the Hopf fibration (Lemmas \ref{lemma:homology_link} and \ref{lemma:link_tangent_cone_BP}). This gives Proposition \ref{prop:first_pair}.

\smallskip
\noindent{\it A scale invariant.} The other exponents are not seen by the tangent cone: for instance, $V(z_1^2+z_2^3)$ and $V(z_1^2+z_2^5)$ have the same tangent cone, with the same relative multiplicity. To detect them, we compare the homology of the sets $X[p,s]=X\cap\overline B(p,s)$, $p\in X$, at different scales. This is inspired by the moderately discontinuous homology of \cite{FernandezdeBobadillaHPS:2022}; however, we use this idea at a much more elementary level: we do not need the MD homology itself, but only the homology of the sets $X[p,s]$ and the maps induced by inclusions. For $q\geq0$, $\beta\in\R$ and $\lambda\geq1$, let $\mathcal S^X_q(\beta,\lambda)$ be the set of points $p\in X\setminus\{0\}$ such that, for some $s\in(0,|p|^\beta]$, the map $\widetilde H_q(X[p,s];\Q)\to\widetilde H_q(X[p,\lambda s];\Q)$ induced by the inclusion is nonzero. If $\varphi\colon(X,0)\to(Y,0)$ is a bi-Lipschitz homeomorphism with constant $L$, then $\varphi(X[p,s])\subset Y[\varphi(p),Ls]$ and $\varphi^{-1}(Y[\varphi(p),L\lambda s])\subset X[p,L^2\lambda s]$; hence, near $0$, $\varphi$ maps $\mathcal S^X_q(\beta,L^2\lambda)$ into $\mathcal S^Y_q(\beta',\lambda)$ for all $1\leq\beta'<\beta$ (Lemma \ref{lemma:interleaving}). The directions along which these sets approach $0$ are compared by means of the limits of the rescaled maps $\varphi(t_k\,\cdot)/t_k$, as in the construction of the tangent map of \cite{Sampaio:2016} (Lemma \ref{lemma:rescaling}).

\smallskip
\noindent{\it The scales of the vanishing cycles.} Let $q=m_1-1$ and $P=z_1^{e_1}+\cdots+z_{m_1}^{e_1}$. A ball centred at $p\in X$ can carry homology only if its radius is at least of the order of $|\nabla f(p)|^{1/(e_1-1)}$, since smaller balls meet $X$ in contractible sets (Lemma \ref{lemma:flat}). Conversely, near suitable points, $X$ is a trivial fibration over a disc in the space of the last $n-m_1$ coordinates, whose fibres are Milnor fibres of $P$, and their vanishing cycles give nonzero classes in degree $q$ at this scale (Lemma \ref{lemma:existence_cycles}). Estimating $|\nabla f|$ on $X$ near the subspaces $L_j=\{z_1=\cdots=z_{n_j}=0\}$ leads to the numbers
$$
\ell_j=\frac{e_j-1}{e_1-1}\qquad\mbox{and}\qquad\gamma_{j+1}=\frac{e_{j+1}(e_j-1)}{e_j(e_1-1)},
$$
which satisfy $1=\ell_1<\gamma_2<\ell_2<\cdots<\gamma_r<\ell_r$, and to Proposition \ref{prop:scales}: if $\mathcal S(\beta)=\mathcal S^X_q(\beta,\lambda)$ and $1\leq j\leq r-1$, then the tangent cone of $\mathcal S(\beta)$ at $0$ is $L_j$ for $\ell_j<\beta<\gamma_{j+1}$, and it is contained in a closed cone $Z_j$ with empty interior in $L_j$ for $\beta>\gamma_{j+1}$; moreover, $\mathcal S(\beta)$ does not accumulate at $0$ for $\beta>\ell_r$. For instance, near the point $(0,t)$, the curve $V(z_1^2+z_2^3)$ consists of two sheets at distance comparable to $t^{3/2}$, and $\gamma_2=3/2$, while $\gamma_2=5/2$ for $z_1^2+z_2^5$.

\smallskip
\noindent{\it Conclusion.} Let $Y=V(g)$, and denote the objects attached to $g$ with primes. By Proposition \ref{prop:first_pair}, $e_1=e'_1$ and $m_1=m'_1$. Assume that $e_i=e'_i$ for $i\leq j$ and $m_i=m'_i$ for $i<j$, with $j<r$ and $j<r'$. By the two previous steps, the rescaled limits of $\varphi$ map $L_j$ homeomorphically onto $L'_j$, so $m_j=m'_j$. Moreover, $\gamma_{j+1}=\gamma'_{j+1}$, since otherwise, say if $\gamma_{j+1}<\gamma'_{j+1}$, the rescaled limits of $\varphi^{-1}$ would map $L'_j$ onto $L_j$ and into $Z_j$; as $\gamma_{j+1}$ is a strictly increasing function of $e_{j+1}$ once $e_1$ and $e_j$ are fixed, $e_{j+1}=e'_{j+1}$. The same kind of argument shows that $r=r'$, and Theorem \ref{thm:main} follows by induction (Section \ref{section:proof}).

\subsection*{Organization of the paper}
The paper is organized as follows. Section \ref{section:preliminaries} contains preliminaries. In Section \ref{section:first_pair}, we recall the homology of the links of homogeneous hypersurfaces with isolated singularities and we prove Proposition \ref{prop:first_pair}. Sections \ref{section:balls}, \ref{section:local} and \ref{section:scales} contain the comparison of balls under bi-Lipschitz maps, some local lemmas, and the computation of the scales of the vanishing cycles. Theorem \ref{thm:main} is proved in Section \ref{section:proof}, and its consequences are given in Section \ref{section:consequences}.

\section{Preliminaries}\label{section:preliminaries}

\subsection{Notation}
For a holomorphic germ $f\colon(\C^n,0)\to(\C,0)$, we denote $V(f)=f^{-1}(0)$. If $f=f_m+f_{m+1}+\cdots$, where $f_k$ is homogeneous of degree $k$ and $f_m\neq0$, we write ${\rm ord}_0f=m$ and $in(f)=f_m$; when $f$ is reduced, the multiplicity of $V(f)$ at $0$ is $m(V(f),0)={\rm ord}_0 f$. We denote by $\eta\in H^2(\C\PP^{n-1};\Z)$ the class of a hyperplane and by $\Z_d=\Z/d\Z$. For a closed real cone $X\subset\R^N$ (i.e., $tx\in X$ for all $x\in X$ and $t\geq 0$), its {\bf link} is $K_X:=X\cap \Sp^{N-1}$; if $f$ is a homogeneous polynomial, we write $K(f):=K_{V(f)}$.

\subsection{Brieskorn-Pham polynomials}

\begin{definition}\label{def:Exp}
Let $f(z)=z_1^{a_1}+\cdots+z_n^{a_n}$ be a Brieskorn-Pham polynomial; after a permutation of the coordinates, we assume $a_1\leq a_2\leq\cdots\leq a_n$. If $a_1=1$, we set $Exp(f):=\{(1,1)\}$. If $a_1\geq 2$, let $e_1<e_2<\cdots<e_r$ be the distinct values of $a_1,\dots,a_n$, and let $m_j:=\#\{i;\, a_i=e_j\}$; we set
$$
Exp(f):=\{(e_1,m_1),(e_2,m_2),\dots,(e_r,m_r)\}.
$$
We also write $m_1(f)=m_1$ (and $m_1(f)=1$ if $a_1=1$).
\end{definition}

Thus, when $a_1\geq 2$, $Exp(f)$ is the multiset $\{a_1,\dots,a_n\}$ written as a list of pairs (value, multiplicity), and Theorem \ref{thm:main} says that $Exp(f)=Exp(g)$. If $n\geq 2$, a Brieskorn-Pham polynomial $f$ is reduced: it has no critical point if $a_1=1$, and an isolated critical point at $0$ if $a_1\geq 2$. Hence $V(f)$ is smooth at $0$ if and only if $a_1=1$, $m(V(f),0)=a_1=e_1$, and, if $a_1\geq2$, $in(f)=z_1^{e_1}+\cdots+z_{m_1}^{e_1}$.

\subsection{Tangent cones, Lipschitz regularity and relative multiplicities}

For a set $A\subset \R^N$ with $0\in\overline{A}$, we denote by $C(A,0)$ its tangent cone at $0$, i.e., the set of vectors $v$ for which there are sequences $x_i\in A\setminus\{0\}$, $x_i\to0$, and $t_i>0$ such that $x_i/t_i\to v$. If $f\colon(\C^n,0)\to(\C,0)$ is a holomorphic germ, then $C(V(f),0)=V(in(f))$ (see, e.g., \cite{Chirka:1989}). All bi-Lipschitz homeomorphisms between germs of sets are considered with respect to the outer metric.

\begin{theorem}[{\cite[Theorem 3.2]{Sampaio:2016}, see also \cite[Theorem 3.11]{FernandesS:2023}}]\label{thm:tangent_cones}
Let $X\subset\R^N$ and $Y\subset \R^M$ be subanalytic sets with $0\in X\cap Y$. If $\varphi\colon (X,0)\to (Y,0)$ is a bi-Lipschitz homeomorphism, then there is a bi-Lipschitz homeomorphism $d\varphi\colon C(X,0)\to C(Y,0)$ with $d\varphi(0)=0$.
\end{theorem}

\begin{theorem}[Lipschitz regularity theorem, {\cite[Theorem 4.2]{Sampaio:2016}, \cite{BirbrairFLS:2016}}]\label{thm:lip_regularity}
Let $X\subset\C^n$ be a complex analytic set and $p\in X$. If there is a bi-Lipschitz homeomorphism between the germ $(X,p)$ and the germ of a Euclidean space at $0$, then $X$ is smooth at $p$.
\end{theorem}

\begin{corollary}\label{cor:sing_to_sing}
Let $X\subset\C^n$ and $Y\subset\C^m$ be complex analytic sets and let $\varphi\colon X\cap U\to Y\cap V$ be a bi-Lipschitz homeomorphism, where $U$ and $V$ are open sets. Then $\varphi(\Sing{X}\cap U)=\Sing{Y}\cap V$. In particular, if $X$ and $Y$ are complex cones and $\varphi(0)=0$, then $X$ is smooth at $0$ (i.e., $X$ is a linear subspace) if and only if $Y$ is smooth at $0$ (i.e., $Y$ is a linear subspace).
\end{corollary}
\begin{proof}
If $X$ is smooth at $p$, then $(Y,\varphi(p))$ is bi-Lipschitz homeomorphic to a germ of a Euclidean space, so $Y$ is smooth at $\varphi(p)$ by Theorem \ref{thm:lip_regularity}; use $\varphi^{-1}$ for the converse. A complex cone which is smooth at $0$ coincides with its tangent space at $0$.
\end{proof}

Let $X\subset \C^n$ be a pure dimensional complex analytic set with $0\in X$, and let $X_1,\dots,X_r$ be the irreducible components of $C(X,0)$. Let $\rho\colon \Sp^{2n-1}\times[0,+\infty)\to\C^n$, $\rho(x,t)=tx$, be the spherical blowing-up. For a generic point $x\in (X_j\cap\Sp^{2n-1})\times\{0\}$, the number of connected components of the germ of $\rho^{-1}(X\setminus\{0\})$ at $x$ is constant; it is denoted by $\kappa_X(X_j)$ and is called the {\bf relative multiplicity} of $X_j$ (these are the numbers $n_j$ of Kurdyka and Raby \cite{KurdykaR:1989}).

\begin{proposition}[{\cite{KurdykaR:1989}, see \cite[Equation (1)]{FernandesS:2016} and \cite[Proposition 5.2]{FernandesS:2023}}]\label{prop:mult_relative}
With the above notation, $m(X,0)=\sum_{j=1}^r \kappa_X(X_j)\, m(X_j,0)$. Moreover, since each $X_j$ is a cone, $m(X_j,0)={\rm deg}(X_j)$.
\end{proposition}

\begin{theorem}[{\cite[Proposition 1.6]{FernandesS:2016}, \cite[Theorems 5.1 and 5.3]{FernandesS:2023}}]\label{thm:relative_mult}
Let $X\subset \C^n$ and $Y\subset\C^m$ be complex analytic sets of pure dimension $p$, with $0\in X\cap Y$, and let $X_1,\dots,X_r$ and $Y_1,\dots,Y_s$ be the irreducible components of $C(X,0)$ and $C(Y,0)$, respectively. If there is a bi-Lipschitz homeomorphism $\varphi\colon (X,0)\to (Y,0)$, then $r=s$, and there are a bijection $\sigma$ of $\{1,\dots,r\}$ and a bi-Lipschitz homeomorphism $d\varphi\colon C(X,0)\to C(Y,0)$ as in Theorem \ref{thm:tangent_cones} such that $d\varphi(X_i)=Y_{\sigma(i)}$ and $\kappa_X(X_i)=\kappa_Y(Y_{\sigma(i)})$ for all $i$.
\end{theorem}

In \cite{FernandesS:2016} the statement of Theorem \ref{thm:relative_mult} is given for ambient bi-Lipschitz homeomorphisms, but its proof only uses a bi-Lipschitz homeomorphism $(X,0)\to (Y,0)$; the general statement is \cite[Theorems 5.1 and 5.3]{FernandesS:2023}.

\subsection{Links and local homology}

\begin{lemma}\label{lemma:local_homology}
Let $X\subset\R^N$ and $Y\subset \R^M$ be closed real cones with $0\in X\cap Y$. If there is a homeomorphism of germs $\psi\colon (X,0)\to (Y,0)$, then $\widetilde H_j(K_X)\cong \widetilde H_j(K_Y)$ for all $j$.
\end{lemma}
\begin{proof}
Since $X$ is a cone, $X\cap \mathring{B}_\varepsilon$ is homeomorphic to the open cone over $K_X$; in particular, it is contractible and $X\cap \mathring{B}_\varepsilon\setminus\{0\}\cong K_X\times (0,\varepsilon)$. The long exact sequence of the pair gives $H_{j}(X\cap \mathring{B}_\varepsilon,X\cap \mathring{B}_\varepsilon\setminus\{0\})\cong \widetilde H_{j-1}(K_X)$. By excision, $H_j(U,U\setminus\{0\})\cong H_j(X\cap \mathring{B}_\varepsilon,X\cap \mathring{B}_\varepsilon\setminus\{0\})$ for every open neighbourhood $U$ of $0$ in $X$. The same holds for $Y$, and $\psi$ induces an isomorphism $H_j(U,U\setminus\{0\})\cong H_j(\psi(U),\psi(U)\setminus\{0\})$, where $U$ is the (open) domain of $\psi$.
\end{proof}

If $f\colon\C^n\to\C$ is a homogeneous polynomial, then $V(f)$ is a cone and $V(f)\setminus\{0\}\cong K(f)\times(0,+\infty)$, so $H_j(V(f)\setminus\{0\})\cong H_j(K(f))$.

\section{The first exponent and its multiplicity}\label{section:first_pair}

We first recall the homology of the links of homogeneous hypersurfaces with an isolated singularity in the middle dimensions (see also \cite{FernandesFS:2018, FernandesJS:2024}). For integers $n\geq 3$ and $d\geq 1$, let
$$
\beta_n(d):=\frac{(d-1)^n+(-1)^n(d-1)}{d}.
$$

\begin{lemma}\label{lemma:homology_link}
Let $f\colon\C^n\to\C$, $n\geq 3$, be a homogeneous polynomial of degree $d\geq 1$ with an isolated singularity at the origin, and let $K=K(f)$. Then
$$
H_{n-2}(K)\cong \left\{\begin{array}{ll}
\Z^{\beta_n(d)}, & \mbox{if } n \mbox{ is even},\\
\Z^{\beta_n(d)}\oplus \Z_d, & \mbox{if } n \mbox{ is odd}.
\end{array}\right.
$$
Moreover, $b_{n-1}(K)=b_{n-2}(K)=\beta_n(d)$.
\end{lemma}
\begin{proof}
Let $M=\PP V(f)\subset\C\PP^{n-1}$, $\iota\colon M\hookrightarrow \C\PP^{n-1}$ the inclusion, and $N:=n-2=\dim_\C M\geq 1$. Since $f$ has an isolated singularity at $0$, $M$ is a smooth connected hypersurface of degree $d$, so $\iota_*[M]=d[\C\PP^{N}]$ in $H_{2N}(\C\PP^{n-1})$.

\smallskip
\noindent{\it Step 1: the homology of $M$.} By the Lefschetz hyperplane theorem (see \cite{AndreottiF:1959} or \cite[Chapter 5]{Dimca:1992}), $\iota_*\colon H_i(M)\to H_i(\C\PP^{n-1})$ is an isomorphism for $i<N$ and is surjective for $i=N$, and $\iota^*\colon H^i(\C\PP^{n-1})\to H^i(M)$ is an isomorphism for $i<N$. By Poincar\'e duality and the universal coefficient theorem, $H_i(M)\cong H_i(\C\PP^N)$ for $i\neq N$, $H_N(M)$ is free, and for $N<2j\leq 2N$ the group $H_{2j}(M)\cong\Z$ is generated by $\iota^*\eta^{N-j}\cap[M]$. Let $b:=b_N(M)$. Counting the Betti numbers, we get
\begin{equation}\label{eq:chi_M_b}
\chi(M)=N+b \ \ \mbox{if } N \mbox{ is even}, \qquad \chi(M)=N+1-b \ \ \mbox{if } N \mbox{ is odd}.
\end{equation}
On the other hand, $F_f=f^{-1}(1)\to \C\PP^{n-1}\setminus M$, $z\mapsto[z]$, is an unramified covering of degree $d$, and $\chi(F_f)=1+(-1)^{n-1}(d-1)^n$, since $F_f$ has the homotopy type of a bouquet of $(d-1)^n$ spheres of dimension $n-1$ (see \cite{MilnorO:1970} or \cite[\S 9]{Milnor:1968}). Thus
\begin{equation}\label{eq:chi_M}
\chi(M)=n-\chi(\C\PP^{n-1}\setminus M)=n-\frac{1+(-1)^{n-1}(d-1)^n}{d}=\frac{(1-d)^n-1}{d}+n.
\end{equation}

\smallskip
\noindent{\it Step 2: the Gysin sequence.} Since $V(f)$ is invariant under the action of $\Sp^1$, $K=\pi^{-1}(M)$, where $\pi\colon\Sp^{2n-1}\to\C\PP^{n-1}$ is the Hopf fibration. Thus $p=\pi|_K\colon K\to M$ is a principal $\Sp^1$-bundle whose Euler class is $e=\pm\iota^*\eta$. The homology Gysin sequence of $p$ (see, e.g., \cite[\S 12]{MilnorS:1974} for the cohomological version; the homological one is obtained in the same way) gives, for each $i$, a short exact sequence
\begin{multline}\label{eq:gysin_short}
0\to {\rm coker}\big(H_{i+1}(M)\xrightarrow{\cap e}H_{i-1}(M)\big)\to H_i(K)\\ \to {\rm ker}\big(H_{i}(M)\xrightarrow{\cap e}H_{i-2}(M)\big)\to 0.
\end{multline}
We apply it with $i=N=n-2$.

\smallskip
\noindent{\it Case $n$ even, i.e., $N\geq 2$ even.} Then $H_{N-1}(M)=0$, so the cokernel in \eqref{eq:gysin_short} vanishes. Let us show that $\cap e\colon H_N(M)\to H_{N-2}(M)\cong \Z$ is surjective. By Step 1, there is $x\in H_N(M)$ with $\iota_*x=[\C\PP^{N/2}]$, so $\langle\iota^*\eta^{N/2},x\rangle=1$. Then $\langle \iota^*\eta^{N/2-1},x\cap\iota^*\eta\rangle=\langle\iota^*\eta^{N/2},x\rangle=1$, hence $x\cap e=\pm x\cap \iota^*\eta$ is a generator of $H_{N-2}(M)\cong\Z$. Since $H_N(M)\cong \Z^b$, we obtain $H_N(K)\cong\Z^{b-1}$. By \eqref{eq:chi_M_b} and \eqref{eq:chi_M},
$$
b-1=\chi(M)-n+1=\frac{(1-d)^n-1}{d}+1=\frac{(d-1)^n+(d-1)}{d}=\beta_n(d).
$$

\smallskip
\noindent{\it Case $n$ odd, i.e., $N\geq 1$ odd.} Now $H_{N-2}(M)=0$, so the kernel in \eqref{eq:gysin_short} is $H_N(M)\cong\Z^b$. The group $H_{N+1}(M)\cong \Z$ is generated by $y=\iota^*\eta^{(N-1)/2}\cap [M]$, and $H_{N-1}(M)\cong \Z$ is generated by an element $x$ with $\langle \iota^*\eta^{(N-1)/2},x\rangle=1$ (Step 1). Write $y\cap \iota^*\eta=cx$. Evaluating $\iota^*\eta^{(N-1)/2}$, we get
$$
c=\langle\iota^*\eta^{(N-1)/2},y\cap\iota^*\eta\rangle=\langle\iota^*\eta^{N},[M]\rangle=\langle\eta^N,\iota_*[M]\rangle=d.
$$
Hence the cokernel in \eqref{eq:gysin_short} is $\Z_d$, and, since $\Z^b$ is free, the sequence splits: $H_N(K)\cong \Z^b\oplus\Z_d$. By \eqref{eq:chi_M_b} and \eqref{eq:chi_M}, and since $(1-d)^n=-(d-1)^n$,
$$
b=n-1-\chi(M)=-1-\frac{(1-d)^n-1}{d}=\frac{(d-1)^n-(d-1)}{d}=\beta_n(d).
$$

Finally, $K$ is a closed orientable manifold of dimension $2n-3$ (it is the total space of an oriented circle bundle over a complex manifold), so Poincar\'e duality gives $b_{n-1}(K)=b_{(2n-3)-(n-1)}(K)=b_{n-2}(K)$.
\end{proof}

\begin{remark}
For $n=3$, Lemma \ref{lemma:homology_link} gives $H_1(K(f))\cong \Z^{(d-1)(d-2)}\oplus\Z_d$, in accordance with the computations in \cite{FernandesFS:2018, FernandesJS:2024}.
\end{remark}

\begin{lemma}\label{lemma:beta_increasing}
Let $n\geq 3$. Then $\beta_n(1)=0$, $\beta_n(2)=\frac{1+(-1)^n}{2}$, and $d\mapsto\beta_n(d)$ is strictly increasing on $\{d\in\Z;\, d\geq 2\}$. In particular, $\beta_n$ is injective on $\{d\geq 1\}$ if $n$ is even, and on $\{d\geq 2\}$ if $n$ is odd.
\end{lemma}
\begin{proof}
The values at $d=1,2$ are direct. Write $e=d-1$ and $B(e)=\frac{e^n+(-1)^ne}{e+1}$ for real $e\geq 1$, so that $\beta_n(d)=B(d-1)$. Then
\begin{align*}
B'(e)&=\frac{(ne^{n-1}+(-1)^n)(e+1)-(e^n+(-1)^ne)}{(e+1)^2}\\
&=\frac{(n-1)e^n+ne^{n-1}+(-1)^n}{(e+1)^2}\geq \frac{2n-2}{(e+1)^2}>0
\end{align*}
for $e\geq 1$. Thus $B$ is strictly increasing on $[1,+\infty)$, i.e., $\beta_n$ is strictly increasing on $\{d\geq 2\}$. If $n$ is even, $\beta_n(1)=0<1=\beta_n(2)$, which gives the injectivity on $\{d\geq 1\}$.
\end{proof}

For integers $a\geq 1$ and $1\leq r\leq n$, let $F_{a,r}:=\{z\in\C^r;\, z_1^a+\cdots+z_r^a=0\}$, so that $F_{a,r}\times\C^{n-r}=V(z_1^a+\cdots+z_r^a)\subset\C^n$.

\begin{lemma}\label{lemma:link_tangent_cone_BP}
Let $a\geq 2$, $2\leq r\leq n$ and $Z=F_{a,r}\times\C^{n-r}\subset\C^n$. Then $\widetilde H_j(K_Z)=0$ for $j<2n-r-2$, and
$$\widetilde H_{2n-r-2}(K_Z)\cong \widetilde H_{r-2}(K_{F_{a,r}})\cong\left\{\begin{array}{ll}
\Z^{a-1}, & \mbox{if } r=2,\\
\Z^{\beta_r(a)}, & \mbox{if } r\geq 4 \mbox{ is even},\\
\Z^{\beta_r(a)}\oplus\Z_a, & \mbox{if } r\geq 3 \mbox{ is odd}.
\end{array}\right.$$
In particular, $\widetilde H_{2n-r-2}(K_Z)\neq 0$.
\end{lemma}
\begin{proof}
The link of a product of complex cones is the join of their links; hence $K_Z$ is homeomorphic to the join $K_{F_{a,r}}*\Sp^{2(n-r)-1}$ (with $K_Z=K_{F_{a,r}}$ if $r=n$), which is homeomorphic to the $2(n-r)$-fold suspension of $K_{F_{a,r}}$. Thus $\widetilde H_j(K_Z)\cong\widetilde H_{j-2(n-r)}(K_{F_{a,r}})$. If $r=2$, then $F_{a,2}$ is the union of $a$ distinct lines and $K_{F_{a,2}}$ is a disjoint union of $a$ circles. If $r\geq 3$, then $K_{F_{a,r}}$ is $(r-3)$-connected \cite[Theorem 5.2]{Milnor:1968}, and $H_{r-2}(K_{F_{a,r}})$ is given by Lemma \ref{lemma:homology_link}. Finally, the group is nonzero: this is clear if $r=2$ or $r$ is odd (since $a\geq 2$), and if $r\geq 4$ is even, then $\beta_r(a)\geq\beta_r(2)=1$ by Lemma \ref{lemma:beta_increasing}.
\end{proof}

\begin{proposition}[{\cite[Theorem 3.1]{FernandesJS:2024}}]\label{prop:first_pair}
Let $f$ and $g$ be Brieskorn-Pham polynomials on $\C^n$, $n\geq 2$, and assume that there is a bi-Lipschitz homeomorphism $\varphi\colon(V(f),0)\to (V(g),0)$. Then $m(V(f),0)=m(V(g),0)$ and $m_1(f)=m_1(g)$.
\end{proposition}
\begin{proof}
Let $a=m(V(f),0)$, $b=m(V(g),0)$, $r=m_1(f)$ and $l=m_1(g)$.

\smallskip
\noindent{\it Step 0.} We have $a=1$ (resp. $b=1$) if and only if $V(f)$ (resp. $V(g)$) is smooth at $0$. By Corollary \ref{cor:sing_to_sing}, $a=1$ if and only if $b=1$, and in this case $r=l=1$ by definition. So we may assume $a,b\geq 2$. Then $C(V(f),0)=V(in(f))=Z_f:=F_{a,r}\times\C^{n-r}$ and $C(V(g),0)=Z_g:=F_{b,l}\times\C^{n-l}$, and, by Theorem \ref{thm:tangent_cones}, there is a bi-Lipschitz homeomorphism $\psi\colon Z_f\to Z_g$ with $\psi(0)=0$.

\smallskip
\noindent{\it Step 1: $r=1$ if and only if $l=1$, and in this case $a=b$.} If $r=1$, then $Z_f$ is the hyperplane $\{z_1=0\}$. If $r\geq 2$, the polynomial $z_1^a+\cdots+z_r^a$ has an isolated critical point in $\C^r$, hence it is reduced, and $Z_f$ is a reduced cone of degree $a\geq 2$, so it is not a linear subspace. The same holds for $g$. By Corollary \ref{cor:sing_to_sing}, $r=1$ if and only if $l=1$. If $r=l=1$, then $C(V(f),0)$ and $C(V(g),0)$ are hyperplanes and, by Proposition \ref{prop:mult_relative}, $\kappa_{V(f)}(C(V(f),0))=a$ and $\kappa_{V(g)}(C(V(g),0))=b$. By Theorem \ref{thm:relative_mult}, $a=b$.

\smallskip
\noindent{\it Step 2: if $r,l\geq 2$, then $r=l$ and $a=b$.} By Lemma \ref{lemma:local_homology} applied to $\psi$, $\widetilde H_j(K_{Z_f})\cong \widetilde H_j(K_{Z_g})$ for all $j$. By Lemma \ref{lemma:link_tangent_cone_BP}, the smallest $j$ with $\widetilde H_j(K_{Z_f})\neq 0$ is $2n-r-2$, and the smallest $j$ with $\widetilde H_j(K_{Z_g})\neq 0$ is $2n-l-2$; hence $r=l$. Moreover, by Lemma \ref{lemma:link_tangent_cone_BP}, $\widetilde H_{r-2}(K_{F_{a,r}})\cong\widetilde H_{r-2}(K_{F_{b,r}})$. If $r=2$, this gives $a-1=b-1$. If $r\geq 4$ is even, it gives $\beta_r(a)=\beta_r(b)$, and $a=b$ by Lemma \ref{lemma:beta_increasing}, since $a,b\geq 2$. If $r\geq 3$ is odd, the torsion subgroups $\Z_a$ and $\Z_b$ are isomorphic, so $a=b$.
\end{proof}

\section{Homology of small balls under bi-Lipschitz maps}\label{section:balls}

From now on, all homology groups have rational coefficients. For a set $X\subset\R^N$, a point $p\in X$ and $s>0$, let $X[p,s]:=X\cap \overline{B}(p,s)$, where $\overline{B}(p,s)$ is the closed Euclidean ball. For an integer $q\geq 0$ and $0<s\leq S$, let
$$
\iota^X_p(s,S)\colon \widetilde H_q(X[p,s])\to \widetilde H_q(X[p,S])
$$
be the map induced by the inclusion. For real numbers $\beta$ and $\lambda\geq 1$, let
$$
\mathcal S^X_q(\beta,\lambda):=\{p\in X\setminus\{0\};\ \mbox{there is } s\in (0,|p|^\beta] \mbox{ such that } \iota^X_p(s,\lambda s)\neq 0\}.
$$
In what follows, $X$ and $Y$ are closed subsets of $\R^N$ with $0\in X\cap Y$, and $\varphi\colon X\cap U\to Y\cap V$ is a homeomorphism with $\varphi(0)=0$, where $U$ and $V$ are open neighbourhoods of $0$, such that, for some $L\geq 1$,
\begin{equation}\label{eq:L_bilip}
\frac{1}{L}|x-x'|\leq |\varphi(x)-\varphi(x')|\leq L|x-x'|\quad \mbox{for all } x,x'\in X\cap U.
\end{equation}

\begin{lemma}\label{lemma:interleaving}
Let $q\geq 0$, $\lambda\geq 1$ and $1\leq\beta'<\beta$. There is $\varepsilon>0$ such that, if $p\in \mathcal S^X_q(\beta,L^2\lambda)$ and $|p|<\varepsilon$, then $\varphi(p)\in \mathcal S^Y_q(\beta',\lambda)$.
\end{lemma}
\begin{proof}
Choose $0<\varepsilon<1$ such that $B(0,(1+L^2\lambda)\varepsilon)\subset U$, $B(0,L(1+\lambda)\varepsilon)\subset V$ and $L^{1+\beta}(L\varepsilon)^{\beta-\beta'}\leq 1$. Let $p\in \mathcal S^X_q(\beta,L^2\lambda)$ with $|p|<\varepsilon$, and let $0<s\leq |p|^\beta$ be such that $\iota^X_p(s,L^2\lambda s)\neq 0$. Since $\beta\geq1$, we have $s\leq|p|<\varepsilon$, hence $X[p,L^2\lambda s]\subset X\cap U$, and $Y[y,L\lambda s]\subset Y\cap V$, where $y=\varphi(p)$. By \eqref{eq:L_bilip}, $\varphi(X[p,s])\subset Y[y,Ls]$ and $\varphi^{-1}(Y[y,L\lambda s])\subset X[p,L^2\lambda s]$. Thus the composition
$$
X[p,s]\xrightarrow{\ \varphi\ }Y[y,Ls]\subset Y[y,L\lambda s]\xrightarrow{\ \varphi^{-1}\ } X[p,L^2\lambda s]
$$
is the inclusion, and hence $\iota^X_p(s,L^2\lambda s)=(\varphi^{-1})_*\circ \iota^Y_y(Ls,\lambda Ls)\circ \varphi_*$. Therefore $\iota^Y_y(Ls,\lambda Ls)\neq 0$. Moreover, $y\neq 0$, $|y|\leq L|p|<L\varepsilon$ and $|p|\leq L|y|$, so
$$
Ls\leq L|p|^\beta\leq L^{1+\beta}|y|^{\beta}=L^{1+\beta}|y|^{\beta-\beta'}|y|^{\beta'}\leq |y|^{\beta'}.
$$
Hence $y\in \mathcal S^Y_q(\beta',\lambda)$.
\end{proof}

The next lemma is the construction of the tangent map of \cite{Sampaio:2016} (see Theorem \ref{thm:tangent_cones}); we state it in the form we need and include the short proof.

\begin{lemma}\label{lemma:rescaling}
Let $(t_k)$ be a sequence of positive numbers tending to $0$. After passing to a subsequence of $(t_k)$, there are Lipschitz maps $\Phi,\Psi\colon \R^N\to\R^N$ with $\Phi(0)=\Psi(0)=0$ such that:
\begin{enumerate}[label=(\alph*)]
\item if $x_k\in X\cap U$ and $x_k/t_k\to v$, then $\varphi(x_k)/t_k\to \Phi(v)$;
\item if $y_k\in Y\cap V$ and $y_k/t_k\to w$, then $\varphi^{-1}(y_k)/t_k\to \Psi(w)$;
\item let $A_X$ (resp. $A_Y$) be the set of vectors $v$ for which there are $x_k\in X\cap U$ (resp. $y_k\in Y\cap V$) with $x_k/t_k\to v$ (resp. $y_k/t_k\to v$). Then $\Phi(A_X)=A_Y$, $\Psi\circ\Phi(v)=v$ for all $v\in A_X$, $\Phi\circ\Psi(w)=w$ for all $w\in A_Y$, and $\frac{1}{L}|v-v'|\leq|\Phi(v)-\Phi(v')|\leq L|v-v'|$ for all $v,v'\in A_X$.
\end{enumerate}
\end{lemma}
\begin{proof}
Let $\widetilde\varphi,\widetilde\psi\colon\R^N\to\R^N$ be Lipschitz extensions of $\varphi$ and $\varphi^{-1}$ (for instance, apply McShane's extension theorem to each coordinate function). The maps $\Phi_k(x)=\widetilde\varphi(t_kx)/t_k$ and $\Psi_k(x)=\widetilde\psi(t_kx)/t_k$ are Lipschitz with a common constant $c$ and vanish at $0$. By the Arzel\`a-Ascoli theorem and a diagonal argument, after passing to a subsequence, $\Phi_k$ and $\Psi_k$ converge uniformly on compact sets to Lipschitz maps $\Phi$ and $\Psi$, with $\Phi(0)=\Psi(0)=0$.

(a) We have $\varphi(x_k)/t_k=\Phi_k(x_k/t_k)$, so
$|\varphi(x_k)/t_k-\Phi(v)|\leq |\Phi_k(x_k/t_k)-\Phi_k(v)|+|\Phi_k(v)-\Phi(v)|\leq c|x_k/t_k-v|+|\Phi_k(v)-\Phi(v)|\to 0$. Item (b) is analogous.

(c) Let $v,v'\in A_X$, with $x_k/t_k\to v$ and $x_k'/t_k\to v'$. By (a) and \eqref{eq:L_bilip}, $|\Phi(v)-\Phi(v')|=\lim|\varphi(x_k)-\varphi(x'_k)|/t_k$ lies between $\frac{1}{L}|v-v'|$ and $L|v-v'|$. Moreover, $y_k=\varphi(x_k)\in Y\cap V$ and $y_k/t_k\to\Phi(v)$, so $\Phi(v)\in A_Y$, and by (b), $x_k/t_k=\varphi^{-1}(y_k)/t_k\to \Psi(\Phi(v))$, i.e., $\Psi(\Phi(v))=v$. Symmetrically, $\Psi(A_Y)\subset A_X$ and $\Phi(\Psi(w))=w$ for $w\in A_Y$; hence $\Phi(A_X)=A_Y$. Note that $0\in A_X$, since $0\in X\cap U$ (take $x_k=0$); since $\Phi(0)=0$, in particular $|\Phi(v)|\geq|v|/L$ for $v\in A_X$, and, since $\Psi|_{A_Y}=(\Phi|_{A_X})^{-1}$, also $|\Psi(w)|\geq |w|/L$ for $w\in A_Y$.
\end{proof}

When $X$ and $Y$ are subanalytic, $A_X=C(X,0)$ and $A_Y=C(Y,0)$, and Lemma \ref{lemma:rescaling} gives Theorem \ref{thm:tangent_cones}; we shall not need this.

\section{Local lemmas}\label{section:local}

For a holomorphic function $F$, we write $\nabla F=(\partial F/\partial z_1,\dots,\partial F/\partial z_n)$ and $D^2F=(\partial^2F/\partial z_i\partial z_j)_{i,j}$, and $\|D^2F\|$ denotes the operator norm.

\begin{lemma}\label{lemma:graph}
Let $F$ be a holomorphic function on a neighbourhood of $\overline B(p,2r)\subset\C^n$, $r>0$, such that $F(p)=0$, $G:=|\nabla F(p)|>0$ and $\|D^2F(z)\|\leq G/(8r)$ for all $z\in \overline B(p,2r)$. Then $V(F)\cap \overline B(p,r)$ is contractible.
\end{lemma}
\begin{proof}
After a translation and a unitary change of coordinates, we may assume that $p=0$ and $\nabla F(0)=(0,\dots,0,G)$. Write $z=(x,y)\in\C^{n-1}\times\C$. For $z\in \overline B(0,2r)$, we have $\nabla F(z)-\nabla F(0)=\int_0^1D^2F(\tau z)z\,d\tau$, so $|\nabla F(z)-\nabla F(0)|\leq 2r\cdot G/(8r)=G/4$. In particular, on $\Delta:=\{(x,y);\,|x|\leq \sqrt3\,r,\,|y|\leq r\}\subset\overline B(0,2r)$ we have $|\partial F/\partial y-G|\leq G/4$ and $|\partial F/\partial x|\leq G/4$, where $\partial F/\partial x=(\partial F/\partial z_1,\dots,\partial F/\partial z_{n-1})$.

Fix $x$ with $|x|\leq \sqrt3\,r$. If $|y_1|,|y_2|\leq r$, then $F(x,y_2)-F(x,y_1)=(y_2-y_1)\int_0^1\frac{\partial F}{\partial y}(x,y_1+\tau(y_2-y_1))d\tau$, and the integral has modulus $\geq 3G/4$; hence $y\mapsto F(x,y)$ is injective on $\{|y|\leq r\}$. Let $|x|/3<\rho\leq r$ (note that $|x|/3<r$). We have $F(x,y)=F(x,0)+Gy+E(x,y)$ with $|F(x,0)|=|F(x,0)-F(0,0)|\leq G|x|/4$ and $|E(x,y)|=|\int_0^1(\frac{\partial F}{\partial y}(x,\tau y)-G)y\,d\tau|\leq G|y|/4$. Thus, on $|y|=\rho$, $|F(x,y)-Gy|\leq G(|x|+\rho)/4<G\rho=|Gy|$, and by Rouch\'e's theorem $F(x,\cdot)$ has exactly one zero in $\{|y|<\rho\}$. Consequently, there is a unique $u(x)$ with $|u(x)|\leq r$ and $F(x,u(x))=0$, and $|u(x)|\leq |x|/3$. By the implicit function theorem, $u$ is holomorphic for $|x|<\sqrt3\,r$, with $du=-(\partial F/\partial y)^{-1}\partial F/\partial x$, so $\|du\|\leq 1/3$. Hence $V(F)\cap\Delta$ is the graph of $u$ over $\{|x|\leq \sqrt3\,r\}$, and, since $\overline B(0,r)\subset\Delta$, the projection $(x,y)\mapsto x$ maps $V(F)\cap\overline B(0,r)$ homeomorphically onto
$$
W:=\{x\in\C^{n-1};\ |x|\leq r,\ |x|^2+|u(x)|^2\leq r^2\}.
$$
The set $W$ is star-shaped with respect to $0$: if $x\in W$ and $\psi(\tau)=|\tau x|^2+|u(\tau x)|^2$, then for $0<\tau<1$,
$$
\psi'(\tau)=2\tau|x|^2+2{\rm Re}\big(\overline{u(\tau x)}\,du_{\tau x}(x)\big)\geq 2\tau|x|^2-2\frac{\tau|x|}{3}\cdot\frac{|x|}{3}\geq 0,
$$
so $\psi(\tau)\leq\psi(1)\leq r^2$ and $\tau x\in W$ for all $\tau\in[0,1]$. Therefore $W$, and hence $V(F)\cap\overline B(0,r)$, is contractible.
\end{proof}

Until the end of Section \ref{section:scales}, $f(z)=z_1^{a_1}+\cdots+z_n^{a_n}$, $n\geq 2$, is a Brieskorn-Pham polynomial with $2\leq a_1\leq\cdots\leq a_n$, $X=V(f)$, and $Exp(f)=\{(e_1,m_1),\dots,(e_r,m_r)\}$, $e_1<\cdots<e_r$. Let $n_0=0$, $n_j=m_1+\cdots+m_j$ and $I_j=\{i;\,n_{j-1}<i\leq n_j\}=\{i;\, a_i=e_j\}$. We write $m=m_1$, $e=e_1$, $\bar a=a_n$, $z=(z',z'')\in\C^m\times\C^{n-m}$, and
$$
P(z')=\sum_{i\in I_1}z_i^{e},\qquad Q(z'')=\sum_{i>m}z_i^{a_i},\qquad\mbox{so that}\quad f(z)=P(z')+Q(z'').
$$
For $p\in\C^n$, we write $p=(p',p'')$. Since $e\geq2$, we have $|P(z')|\leq\sum_{i\in I_1}|z_i|^e\leq |z'|^e$ and $|\nabla P(z')|\geq e\max_{i\in I_1}|z_i|^{e-1}$. For $w\in\C\setminus\{0\}$, let $E_w:=P^{-1}(w)\subset\C^m$; it is a closed complex submanifold of $\C^m$, since $\nabla P$ vanishes only at $0\notin E_w$. We denote by $\overline B'(\sigma)$ the closed ball of radius $\sigma$ centred at $0$ in $\C^m$.

\begin{lemma}\label{lemma:flat}
Let $\theta:=\big(8\bar a^2(9\bar a2^{\bar a})^{\bar a}\big)^{-1}$. If $p\in X\setminus\{0\}$, $0<\varrho\leq 1$ and $\varrho^{e-1}\leq \theta|\nabla f(p)|$, then $X[p,\varrho]$ is contractible. Consequently, if $p\in X\setminus\{0\}$, $\lambda\geq 1$, $\lambda s\leq 1$ and $\iota^X_p(s,\lambda s)\neq 0$ (in some degree $q$), then
$$
s>\frac{1}{\lambda}\big(\theta|\nabla f(p)|\big)^{\frac{1}{e-1}}.
$$
\end{lemma}
\begin{proof}
Let $G=|\nabla f(p)|$; then $G>0$, since $0$ is the only critical point of $f$, and $G\geq a_i|p_i|^{a_i-1}$ for all $i$. We have $D^2f(z)={\rm diag}\big(a_i(a_i-1)z_i^{a_i-2}\big)$, and $|z_i|\leq|p_i|+2\varrho$ for $z\in\overline B(p,2\varrho)$. Let $c=9\bar a 2^{\bar a}\geq 1$ and fix $i$. If $|p_i|\geq 8\bar a2^{\bar a}\varrho$, then $|p_i|+2\varrho\leq 2|p_i|$ and
\begin{align*}
8\varrho\,a_i(a_i-1)(|p_i|+2\varrho)^{a_i-2}&\leq 8\varrho(a_i-1)2^{a_i-2}\,a_i|p_i|^{a_i-2}\\
&\leq 8\bar a2^{\bar a}\varrho\cdot a_i|p_i|^{a_i-2}\leq a_i|p_i|^{a_i-1}\leq G.
\end{align*}
Otherwise, $|p_i|+2\varrho<c\varrho$, and, since $\varrho\leq 1$ and $a_i\geq e$,
$$
8\varrho\,a_i(a_i-1)(|p_i|+2\varrho)^{a_i-2}\leq 8\bar a^2c^{\bar a}\varrho^{a_i-1}=\theta^{-1}\varrho^{a_i-1}\leq\theta^{-1}\varrho^{e-1}\leq G.
$$
Hence $\|D^2f(z)\|\leq G/(8\varrho)$ on $\overline B(p,2\varrho)$, and $X[p,\varrho]$ is contractible by Lemma \ref{lemma:graph}. For the second statement, if $(\lambda s)^{e-1}\leq\theta G$, then $X[p,\lambda s]$ is contractible, so $\widetilde H_q(X[p,\lambda s])=0$ and $\iota^X_p(s,\lambda s)=0$.
\end{proof}

\begin{lemma}\label{lemma:milnor_fibre_P}
\begin{enumerate}[label=(\alph*)]
\item Let $w\neq 0$. The critical values of the function $|z'|^2$ restricted to $E_w$ are $\leq m|w|^{2/e}$. Hence, if $m|w|^{2/e}<\sigma_1^2\leq\sigma_2^2$, the inclusion $E_w\cap\overline B'(\sigma_1)\subset E_w\cap\overline B'(\sigma_2)$ is a homotopy equivalence, the inclusion $E_w\cap\overline B'(\sigma_1)\subset E_w$ induces isomorphisms in homology, and $\widetilde H_{m-1}(E_w\cap\overline B'(\sigma_1))\cong\Q^{(e-1)^m}\neq 0$.
\item Let $c''\in\C^{n-m}$, $\rho>0$ and $D=\{z''\in\C^{n-m};\,|z''-c''|\leq\rho\}$. Assume that $Q$ has no zero on $D$ and that $\sigma>\sqrt m\,(\max_D|Q|)^{1/e}$. Then the projection $\pi\colon X\cap(\overline B'(\sigma)\times D)\to D$, $\pi(z',z'')=z''$, is a trivial fibre bundle, and its fibre over $z''$ is $(E_{-Q(z'')}\cap\overline B'(\sigma))\times\{z''\}$. In particular, the inclusion of each fibre of $\pi$ into $X\cap(\overline B'(\sigma)\times D)$ is a homotopy equivalence.
\end{enumerate}
\end{lemma}
\begin{proof}
(a) Let $z'\in E_w$ be a critical point of $\psi(z')=|z'|^2$ on $E_w$. Since $d\psi(\xi)=2{\rm Re}\sum_i\xi_i\overline{z_i}$ and $T_{z'}E_w=\{\xi;\, \sum_i\frac{\partial P}{\partial z_i}(z')\xi_i=0\}$ is a complex subspace, the complex linear form $\xi\mapsto\sum_i\xi_i\overline{z_i}$ vanishes on $T_{z'}E_w$, so there is $\nu\in\C$ with $\overline{z_i}=\nu e z_i^{e-1}$ for all $i\in I_1$. Here $\nu\neq0$, since $z'\neq0$. Then $z_i^e=z_i^{e-1}z_i=|z_i|^2/(\nu e)$ for all $i$, so $w=P(z')=|z'|^2/(\nu e)$ and $|z'|^2=e|\nu||w|$. If $z_i\neq0$, then $|z_i|=e|\nu||z_i|^{e-1}$, i.e., $|z_i|^{e-2}=1/(e|\nu|)$. If $e=2$, this gives $|z'|^2=|w|\leq m|w|$. If $e\geq 3$, all the nonzero coordinates have the same modulus $\rho_0=(e|\nu|)^{-1/(e-2)}$; if $k\leq m$ is their number, then $k\rho_0^2=|z'|^2=e|\nu||w|=\rho_0^{2-e}|w|$, so $\rho_0^e=|w|/k$ and $|z'|^2=k^{1-2/e}|w|^{2/e}\leq m|w|^{2/e}$.

Since $\psi$ is proper on $E_w$ and has no critical points in $\psi^{-1}([\sigma_1^2,+\infty))$, the standard deformation lemma of Morse theory (see \cite[Theorem 3.1]{Milnor:1963}) shows that $E_w\cap\overline B'(\sigma_1)$ is a deformation retract of $E_w\cap\overline B'(\sigma_2)$ for every $\sigma_2\geq\sigma_1$; since $E_w$ is the increasing union of the compact sets $E_w\cap\overline B'(\sigma_2)$, the inclusion $E_w\cap\overline B'(\sigma_1)\subset E_w$ induces isomorphisms in homology. Finally, if $\omega^e=w$, then $z'\mapsto\omega z'$ is a diffeomorphism $E_1\to E_w$, and $E_1=P^{-1}(1)$ is diffeomorphic to the Milnor fibre of $P$ at $0$ (see \cite[\S 9]{Milnor:1968}), which has the homotopy type of a bouquet of $\mu(P)=(e-1)^m$ spheres of dimension $m-1$ (see \cite{Pham:1965}, \cite[Theorem 6.5]{Milnor:1968} and \cite{MilnorO:1970}; if $m=1$, $E_w$ consists of $e$ points). Hence $\widetilde H_{m-1}(E_w)\cong\Q^{(e-1)^m}$, and this is nonzero since $e\geq 2$.

(b) By continuity, there is an open neighbourhood $D'$ of $D$ on which $Q$ has no zero and $\sigma^2>m|Q(z'')|^{2/e}$. Let $\mathcal W=\{(z',z'')\in X;\,z''\in D'\}$. If $(z',z'')\in\mathcal W$, then $P(z')=-Q(z'')\neq0$, so $z'\neq 0$ and $\nabla P(z')\neq 0$; hence $\mathcal W$ is a complex submanifold of $\C^n$ and $\pi|_{\mathcal W}\colon\mathcal W\to D'$ is a submersion with fibres $E_{-Q(z'')}\times\{z''\}$. By (a), $|z'|^2$ restricted to each fibre has no critical point on $\{|z'|=\sigma\}$. Therefore $\mathcal W_\sigma=\mathcal W\cap\{|z'|\leq\sigma\}$ is a manifold with boundary $\mathcal W\cap\{|z'|=\sigma\}$, and $\pi$ restricted to $\mathcal W_\sigma$ and to its boundary are proper submersions. By Ehresmann's fibration theorem (for manifolds with boundary), $\pi\colon\mathcal W_\sigma\to D'$ is a locally trivial fibre bundle, which is trivial over the compact convex set $D$ (the usual proof of Ehresmann's theorem applies, with vector fields tangent to the boundary). If $m=1$, each fibre $E_{-Q(z'')}$ consists of $e$ points, $\mathcal W_\sigma=\mathcal W$ for $\sigma$ as above, and $\pi|_{\mathcal W}$ is an $e$-sheeted covering of $D'$, which is trivial over $D$.
\end{proof}

\begin{lemma}\label{lemma:existence_cycles}
Let $p=(p',p'')\in X$ and $0<s\leq S$ be such that:
\begin{enumerate}[label=(E\arabic*)]
\item $s\geq (2\sqrt m+2)|p'|$;
\item $Q(z'')\neq 0$ whenever $|z''-p''|\leq S$;
\item $(2\sqrt m)^e|\nabla Q(z'')|\leq S^{e-1}$ whenever $|z''-p''|\leq S$.
\end{enumerate}
Then $\iota^X_p(s,S)\neq 0$ in degree $q=m-1$.
\end{lemma}
\begin{proof}
Let $D_\rho=\{z'';\,|z''-p''|\leq\rho\}$ and $\Pi(\sigma,\rho)=\overline B'(\sigma)\times D_\rho$. By (E2), $Q(p'')\neq 0$, hence $w_0:=P(p')=-Q(p'')\neq0$ and $p'\neq 0$; moreover $|w_0|\leq|p'|^e$.

{\it A large box.} Let $\Pi_2=\Pi(S+|p'|,S)$. If $|z-p|\leq S$, then $|z'|\leq|z'-p'|+|p'|\leq S+|p'|$ and $|z''-p''|\leq S$; thus $\overline B(p,S)\subset\Pi_2$. By (E2) and (E3), $Q$ has no zero on $D_S$ and
$$
\max_{D_S}|Q|\leq|Q(p'')|+S\max_{D_S}|\nabla Q|\leq|p'|^e+\Big(\frac{S}{2\sqrt m}\Big)^e,
$$
so $\sqrt m(\max_{D_S}|Q|)^{1/e}\leq\sqrt m|p'|+S/2<S$, since $S\geq s\geq(2\sqrt m+2)|p'|>2\sqrt m|p'|$. Hence Lemma \ref{lemma:milnor_fibre_P}(b) applies to $\Pi_2$.

{\it A small box.} Since $|Q(p'')|=|w_0|\leq|p'|^e<2|p'|^e$, there is $\rho_1\in(0,\min\{|p'|,S\}]$ with $\max_{D_{\rho_1}}|Q|\leq 2|p'|^e$. Let $\sigma_1=2\sqrt m|p'|$ and $\Pi_1=\Pi(\sigma_1,\rho_1)$. Since $\sigma_1>2^{1/e}\sqrt m|p'|\geq\sqrt m(\max_{D_{\rho_1}}|Q|)^{1/e}$, Lemma \ref{lemma:milnor_fibre_P}(b) applies to $\Pi_1$. If $z\in\Pi_1$, then $|z-p|^2\leq(\sigma_1+|p'|)^2+\rho_1^2\leq\big((2\sqrt m+1)^2+1\big)|p'|^2\leq(2\sqrt m+2)^2|p'|^2\leq s^2$ by (E1); thus $\Pi_1\subset\overline B(p,s)$.

{\it Conclusion.} We have $X\cap\Pi_1\subset X[p,s]\subset X[p,S]\subset X\cap\Pi_2$. Let $\mathcal F_1=(E_{w_0}\cap\overline B'(\sigma_1))\times\{p''\}$ and $\mathcal F_2=(E_{w_0}\cap\overline B'(S+|p'|))\times\{p''\}$ be the fibres over $p''$ of the projections of $X\cap\Pi_1$ and $X\cap\Pi_2$. In the commutative diagram of inclusions
$$
\xymatrix{\mathcal F_1\ar[r]\ar[d]&\mathcal F_2\ar[d]\\ X\cap\Pi_1\ar[r]&X\cap\Pi_2}
$$
the vertical maps are homotopy equivalences by Lemma \ref{lemma:milnor_fibre_P}(b), and the upper one is a homotopy equivalence by Lemma \ref{lemma:milnor_fibre_P}(a), because $m|w_0|^{2/e}\leq m|p'|^2<\sigma_1^2\leq(S+|p'|)^2$. Hence the inclusion $X\cap\Pi_1\to X\cap\Pi_2$ is a homotopy equivalence, and it induces an isomorphism $\widetilde H_{m-1}(X\cap\Pi_1)\to\widetilde H_{m-1}(X\cap\Pi_2)$ between vector spaces isomorphic to $\widetilde H_{m-1}(E_{w_0})\neq0$. Since this isomorphism factors through $\iota^X_p(s,S)$, we get $\iota^X_p(s,S)\neq 0$.
\end{proof}

\section{Vanishing cycles near the subspaces \texorpdfstring{$L_j$}{Lj}}\label{section:scales}

We keep the above setting. For $0\leq j\leq r$, let
$$
L_j:=\{z\in\C^n;\, z_i=0\mbox{ for all } i\leq n_j\},
$$
so that $L_0=\C^n$, $L_r=\{0\}$, and $C(X,0)=V(P)\times\C^{n-m}\supset L_1$ ($L_1$ is the singular locus of $C(X,0)$ if $m\geq 2$, and $L_1=C(X,0)$ if $m=1$). For $2\leq l\leq r$, let $Q_l(z):=\sum_{i\in I_l}z_i^{e_l}$, so that $Q=Q_2+\cdots+Q_r$, and, for $1\leq j\leq r-1$, let
$$
Z_j:=\{v\in L_j;\ Q_{j+1}(v)=0\}.
$$
Since $I_{j+1}\neq\emptyset$ and the coordinates $z_i$, $i\in I_{j+1}$, are coordinates of $L_j$, the restriction of $Q_{j+1}$ to $L_j$ is a nonzero polynomial, so $Z_j$ is a closed cone with empty interior in $L_j$. Finally, let
$$
\ell_j:=\frac{e_j-1}{e_1-1}\ \ (1\leq j\leq r)\qquad\mbox{and}\qquad\gamma_{j+1}:=\frac{e_{j+1}(e_j-1)}{e_j(e_1-1)}\ \ (1\leq j\leq r-1).
$$
Since $\gamma_{j+1}/\ell_j=e_{j+1}/e_j>1$ and $\ell_{j+1}-\gamma_{j+1}=(e_{j+1}/e_j-1)/(e_1-1)>0$, we have
$$
1=\ell_1<\gamma_2<\ell_2<\gamma_3<\cdots<\gamma_r<\ell_r.
$$
Note that $\gamma_2=e_2/e_1$, that $\gamma_{j+1}\geq e_{j+1}/e_1$, with strict inequality if $j\geq 2$ (since $e_1(e_j-1)\geq e_j(e_1-1)$ if and only if $e_j\geq e_1$), and that $\ell_j$ and $\gamma_{j+1}$ depend only on $e_1,e_j,e_{j+1}$, $\gamma_{j+1}$ being a strictly increasing function of $e_{j+1}$.

\begin{proposition}\label{prop:scales}
Let $q=m_1-1$, $\lambda\geq 1$, and $\mathcal S(\beta)=\mathcal S^X_q(\beta,\lambda)$.
\begin{enumerate}[label=(\alph*)]
\item Let $1\leq j\leq r$ and $\beta>\ell_j$. If $p_k\in\mathcal S(\beta)$, $p_k\to0$, and $p_k/t_k\to w\neq0$ for some sequence $t_k\to0^+$, then $w\in L_j$. In particular, if $\beta>\ell_r$, then $\mathcal S(\beta)\cap B(0,\varepsilon)=\emptyset$ for some $\varepsilon>0$.
\item Let $1\leq j\leq r-1$ and $\beta>\gamma_{j+1}$. If $p_k$, $t_k$ and $w$ are as in (a), then $w\in Z_j$.
\item Let $1\leq j\leq r-1$ and $0\leq\beta<\gamma_{j+1}$. For every unit vector $v\in L_j\setminus Z_j$ and every sequence $t_k\to 0^+$, there are $k_0$ and points $p_k\in\mathcal S(\beta)$, $k\geq k_0$, such that $p_k/t_k\to v$.
\end{enumerate}
\end{proposition}
\begin{proof}
In (a) and (b), replacing $t_k$ by $|p_k|$ and $w$ by $w/|w|$ (note that $|p_k|/t_k\to|w|$), we may assume that $t_k=|p_k|$ and $|w|=1$. Let $s_k\in(0,t_k^\beta]$ be such that $\iota^X_{p_k}(s_k,\lambda s_k)\neq0$. For $k$ large, $t_k<1$ and $\lambda s_k\leq 1$, so, by Lemma \ref{lemma:flat},
\begin{equation}\label{eq:sk_lower}
t_k^\beta\geq s_k>\frac1\lambda\big(\theta|\nabla f(p_k)|\big)^{\frac{1}{e_1-1}}.
\end{equation}

(a) Assume that $w\notin L_j$. Then $w_i\neq0$ for some $i\in I_l$ with $l\leq j$. For $k$ large, $|p_{k,i}|\geq |w_i|t_k/2$, so $|\nabla f(p_k)|\geq e_l|p_{k,i}|^{e_l-1}\geq e_l(|w_i|/2)^{e_l-1}t_k^{e_l-1}$, and \eqref{eq:sk_lower} gives $t_k^\beta\geq c\,t_k^{\ell_l}$ for a constant $c>0$ independent of $k$. Since $\ell_l\leq\ell_j<\beta$ and $t_k\to 0$, this is a contradiction. Hence $w\in L_j$. If $\beta>\ell_r$ and there were $p_k\in\mathcal S(\beta)$ with $p_k\to0$, then, after passing to a subsequence, $p_k/|p_k|\to w$ with $|w|=1$, and $w\in L_r=\{0\}$, which is absurd.

(b) Since $\beta>\gamma_{j+1}>\ell_j$, by (a) we have $w\in L_j$. Assume that $Q_{j+1}(w)\neq0$, and let $\alpha=|Q_{j+1}(w)|/4$. Let
$$
Q_<=Q_2+\cdots+Q_j\quad\mbox{and}\quad Q_>=Q_{j+2}+\cdots+Q_r
$$
(empty sums are zero). Since $f(p_k)=0$, we have $P(p_k')+Q_<(p_k)=-Q_{j+1}(p_k)-Q_>(p_k)$. Now $Q_{j+1}(p_k)=t_k^{e_{j+1}}Q_{j+1}(p_k/t_k)$ with $Q_{j+1}(p_k/t_k)\to Q_{j+1}(w)$, and $|Q_>(p_k)|\leq n\,t_k^{e_{j+2}}$ (if $j+2\leq r$). Hence, for $k$ large, $|P(p'_k)+Q_<(p_k)|\geq 2\alpha t_k^{e_{j+1}}$, and so either $|P(p_k')|\geq\alpha t_k^{e_{j+1}}$ or $|Q_<(p_k)|\geq\alpha t_k^{e_{j+1}}$.

In the first case, $\max_{i\in I_1}|p_{k,i}|\geq(|P(p'_k)|/m)^{1/e_1}\geq(\alpha/m)^{1/e_1}t_k^{e_{j+1}/e_1}$, so
\begin{align*}
|\nabla f(p_k)|\geq e_1\max_{i\in I_1}|p_{k,i}|^{e_1-1}&\geq e_1(\alpha/m)^{\frac{e_1-1}{e_1}}t_k^{\frac{e_{j+1}(e_1-1)}{e_1}}\\
&\geq e_1(\alpha/m)^{\frac{e_1-1}{e_1}}t_k^{(e_1-1)\gamma_{j+1}},
\end{align*}
where we used $e_{j+1}/e_1\leq\gamma_{j+1}$ and $t_k<1$. In the second case (which only occurs if $j\geq2$), there is $i\in I_2\cup\cdots\cup I_j$ with $|p_{k,i}|^{a_i}\geq\alpha t_k^{e_{j+1}}/n$, and since $(a_i-1)/a_i\leq(e_j-1)/e_j$,
\begin{align*}
|\nabla f(p_k)|\geq a_i|p_{k,i}|^{a_i-1}&\geq \min\{1,\alpha/n\}\,t_k^{\frac{e_{j+1}(a_i-1)}{a_i}}\\
&\geq\min\{1,\alpha/n\}\,t_k^{\frac{e_{j+1}(e_j-1)}{e_j}}=\min\{1,\alpha/n\}\,t_k^{(e_1-1)\gamma_{j+1}}.
\end{align*}
In both cases, \eqref{eq:sk_lower} gives $t_k^\beta\geq c\,t_k^{\gamma_{j+1}}$ for a constant $c>0$ independent of $k$, which is impossible for $k$ large since $\beta>\gamma_{j+1}$. Hence $Q_{j+1}(w)=0$, i.e., $w\in Z_j$.

(c) Let $v\in L_j\setminus Z_j$ be a unit vector and $\alpha=|Q_{j+1}(v)|>0$. Write $v=(0,v'')$. It is enough to construct, for each small $t>0$, a point $p(t)\in\mathcal S(\beta)$ with $p(t)/t\to v$ as $t\to 0$, and to take $p_k=p(t_k)$ for $k$ large. In the estimates below, $C_1,C_2,\dots$ denote positive constants independent of $t$, and "for $t$ small" means for $0<t<t_0$, for some $t_0>0$.

{\it Case $j=1$.} Let $p''(t)=tv''$, let $p'(t)=(\omega(t),0,\dots,0)\in\C^m$, where $\omega(t)^{e}=-Q(tv'')$, and let $p(t)=(p'(t),p''(t))$. Then $f(p(t))=0$. Since $v_i=0$ for $i\leq n_1$,
$Q(tv'')=\sum_{l\geq2}t^{e_l}Q_l(v)$, so $|Q(tv'')|=t^{e_2}(\alpha+o(1))$; hence $|p'(t)|=|Q(tv'')|^{1/e}$ satisfies $\frac12\alpha^{1/e}t^{e_2/e}\leq|p'(t)|\leq 2\alpha^{1/e}t^{e_2/e}$ for $t$ small. Since $e_2/e>1$, $p(t)/t\to v$. Let $s=(2\sqrt m+2)|p'(t)|$ and $S=\lambda s$; for $t$ small, $C_1t^{e_2/e}\leq S\leq C_2t^{e_2/e}\leq t$. We check (E1)-(E3) of Lemma \ref{lemma:existence_cycles}. (E1) holds by definition. If $|z''-tv''|\leq S$, then $|z''|\leq 2t$, so $|\nabla Q(z'')|\leq C_3t^{e_2-1}$ (all the exponents of $Q$ are $\geq e_2$). Hence $|Q(z'')-Q(tv'')|\leq C_3St^{e_2-1}\leq C_2C_3t^{e_2/e+e_2-1}<\frac12\alpha t^{e_2}\leq|Q(tv'')|$ for $t$ small, which gives (E2). Since $e_2(e-1)/e<e_2-1$ (as $e_2>e$), we have $C_3t^{e_2-1}\leq(2\sqrt m)^{-e}C_1^{e-1}t^{e_2(e-1)/e}\leq(2\sqrt m)^{-e}S^{e-1}$ for $t$ small, which gives (E3). By Lemma \ref{lemma:existence_cycles}, $\iota^X_{p(t)}(s,\lambda s)\neq0$. Finally, $s\leq C_4t^{e_2/e}\leq(t/2)^\beta\leq|p(t)|^\beta$ for $t$ small, since $\beta<\gamma_2=e_2/e$. Hence $p(t)\in\mathcal S(\beta)$.

{\it Case $j\geq2$.} Fix $\tilde\beta$ with $\max\{\beta,\beta_*\}<\tilde\beta<\gamma_{j+1}$, where
$$
\beta_*:=\max\Big\{\frac{e_{j+1}}{e_1},\ \frac{e_{j+1}}{e_j},\ \gamma_{j+1}\frac{e_1-1}{e_2-1}\Big\}<\gamma_{j+1}
$$
(the first two numbers are $<\gamma_{j+1}$ because $e_j>e_1$, and the third one because $e_2>e_1$). Fix $i_0\in I_j$ and let $\varepsilon_{i_0}$ be the corresponding vector of the canonical basis. Let $H(t)=Q(tv'')=\sum_{l\geq j+1}t^{e_l}Q_l(v)$ (recall that $v_i=0$ for $i\leq n_j$), so $|H(t)|=t^{e_{j+1}}(\alpha+o(1))$. Let $\eta(t)=t^{e\tilde\beta}$, choose $\tau(t)\in\C$ with $\tau(t)^{e_j}=-H(t)-\eta(t)$, and let
$$
p''(t)=tv''+\tau(t)\varepsilon_{i_0},\qquad p'(t)=(\eta(t)^{1/e},0,\dots,0),\qquad p(t)=(p'(t),p''(t)).
$$
Since the $i_0$-th coordinate of $tv''$ is zero, $Q(p''(t))=H(t)+\tau(t)^{e_j}=-\eta(t)=-P(p'(t))$, so $p(t)\in X$. Since $e\tilde\beta>e_{j+1}$, we have $\eta(t)=o(t^{e_{j+1}})$, so $\frac12\alpha t^{e_{j+1}}\leq|\tau(t)|^{e_j}\leq2\alpha t^{e_{j+1}}$ for $t$ small. As $e_{j+1}/e_j>1$ and $\tilde\beta>1$, we have $|\tau(t)|=o(t)$ and $|p'(t)|=t^{\tilde\beta}=o(t)$, hence $p(t)/t\to v$.

Let $s=(2\sqrt m+2)t^{\tilde\beta}=(2\sqrt m+2)|p'(t)|$ and $S=\lambda s$, and let $\Gamma(t)=e_j|\tau(t)|^{e_j-1}$, so that $\Gamma(t)\leq C_5t^{(e_1-1)\gamma_{j+1}}$, because $e_{j+1}(e_j-1)/e_j=(e_1-1)\gamma_{j+1}$. Let $|z''-p''(t)|\leq S$, and write $z''-p''(t)=\delta$. We estimate the partial derivatives of $Q$ at $z''$:
\begin{itemize}
\item for $i=i_0$: since $\tilde\beta>e_{j+1}/e_j$, we have $S\leq|\tau(t)|$ for $t$ small, so $|\partial Q/\partial z_{i_0}(z'')|=e_j|\tau(t)+\delta_{i_0}|^{e_j-1}\leq 2^{e_j-1}\Gamma(t)$;
\item for $i\in(I_2\cup\cdots\cup I_j)\setminus\{i_0\}$: the $i$-th coordinate of $p''(t)$ is zero, so $|\partial Q/\partial z_i(z'')|=a_i|\delta_i|^{a_i-1}\leq\bar aS^{e_2-1}\leq C_6t^{\tilde\beta(e_2-1)}$, and $\tilde\beta(e_2-1)>(e_1-1)\gamma_{j+1}$;
\item for $i\in I_{j+1}\cup\cdots\cup I_r$: $|z_i|\leq 2t$, so $|\partial Q/\partial z_i(z'')|\leq C_7t^{e_{j+1}-1}$, and $e_{j+1}-1>e_{j+1}-e_{j+1}/e_j=(e_1-1)\gamma_{j+1}$.
\end{itemize}
Hence $|\nabla Q(z'')|\leq C_8t^{(e_1-1)\gamma_{j+1}}$ for $t$ small. We check (E1)-(E3). (E1) holds by definition. For (E2), $|Q(z'')-Q(p''(t))|\leq S\,C_8t^{(e_1-1)\gamma_{j+1}}\leq C_9t^{\tilde\beta+(e_1-1)\gamma_{j+1}}<\frac12t^{e\tilde\beta}=\frac12|Q(p''(t))|$ for $t$ small, because $\tilde\beta+(e_1-1)\gamma_{j+1}>\tilde\beta+(e_1-1)\tilde\beta=e\tilde\beta$. For (E3), $(2\sqrt m)^eC_8t^{(e_1-1)\gamma_{j+1}}\leq\big(\lambda(2\sqrt m+2)\big)^{e-1}t^{(e-1)\tilde\beta}=S^{e-1}$ for $t$ small, because $\gamma_{j+1}>\tilde\beta$. By Lemma \ref{lemma:existence_cycles}, $\iota^X_{p(t)}(s,\lambda s)\neq0$. Finally, $s=(2\sqrt m+2)t^{\tilde\beta}\leq(t/2)^\beta\leq|p(t)|^\beta$ for $t$ small, since $\tilde\beta>\beta$. Hence $p(t)\in\mathcal S(\beta)$.
\end{proof}

\section{Proof of Theorem \ref{thm:main}}\label{section:proof}

\begin{theorem}\label{thm:main}

Let $f=z_1^{a_1}+\cdots+z_n^{a_n}$ and $g=z_1^{b_1}+\cdots+z_n^{b_n}$, $n\geq2$, with $2\leq a_1\leq\cdots\leq a_n$ and $2\leq b_1\leq\cdots\leq b_n$. If the germs $(V(f),0)$ and $(V(g),0)$ are bi-Lipschitz homeomorphic, then $a_i=b_i$ for all $i$. 
\end{theorem}
\begin{proof}
Let $\varphi\colon X\cap U\to Y\cap V$ be a bi-Lipschitz homeomorphism representing the given germ, with $\varphi(0)=0$, satisfying \eqref{eq:L_bilip} for some $L\geq 1$. We are going to prove that $Exp(f)=Exp(g)$.

\smallskip
\noindent{\it Step 1: the smooth case.} Since $f$ and $g$ are reduced, $a_1=1$ (resp. $b_1=1$) if and only if $X$ (resp. $Y$) is smooth at $0$. By Corollary \ref{cor:sing_to_sing}, $a_1=1$ if and only if $b_1=1$, and in this case $Exp(f)=Exp(g)=\{(1,1)\}$. From now on, we assume $a_1,b_1\geq 2$, and we write $Exp(f)=\{(e_1,m_1),\dots,(e_r,m_r)\}$ and $Exp(g)=\{(e'_1,m'_1),\dots,(e'_{r'},m'_{r'})\}$. We use the notation of the previous subsection for $f$, and the same notation with primes for $g$ ($L'_j$, $Z'_j$, $\ell'_j$, $\gamma'_{j+1}$, $n'_j$).

\smallskip
\noindent{\it Step 2: the first pair.} By Proposition \ref{prop:first_pair}, $e_1=e'_1$ and $m_1=m'_1$. Let $q=m_1-1=m'_1-1$, and, for $\beta\in\R$ and $\lambda\geq1$, let $\mathcal S(\beta,\lambda)=\mathcal S^X_q(\beta,\lambda)$ and $\mathcal S'(\beta,\lambda)=\mathcal S^Y_q(\beta,\lambda)$. Note that $\ell_j=\ell'_j$ whenever $e_j=e'_j$, since $e_1=e'_1$.

\smallskip
\noindent{\it Step 3: set-up.} Fix a sequence $t_k\to0^+$ and pass to a subsequence as in Lemma \ref{lemma:rescaling}, which gives maps $\Phi$ and $\Psi$. By Lemma \ref{lemma:interleaving}, applied to $\varphi$ and to $\varphi^{-1}$ (which satisfies \eqref{eq:L_bilip} with the same $L$), for all $1\leq\beta'<\beta$ and all sequences $x_k\to 0$ and $y_k\to0$:
\begin{equation}\label{eq:transfer}
x_k\in\mathcal S(\beta,L^2)\Rightarrow \varphi(x_k)\in\mathcal S'(\beta',1),\qquad y_k\in\mathcal S'(\beta,L^2)\Rightarrow\varphi^{-1}(y_k)\in\mathcal S(\beta',1)
\end{equation}
for $k$ large. For $1\leq j\leq r-1$ (resp. $1\leq j\leq r'-1$), let $\Omega_j=\{cv;\,c>0,\ v\in L_j\setminus Z_j,\ |v|=1\}$ (resp. $\Omega'_j$, defined similarly for $g$). Since $Z_j$ is a closed cone with empty interior in $L_j$ containing $0$, we have $\Omega_j=L_j\setminus Z_j$, and $\Omega_j$ is dense in $L_j$. By Proposition \ref{prop:scales}(c), applied to the sequence $(ct_k)$, for every $\beta\in[1,\gamma_{j+1})$ and every $cv\in \Omega_j$ there are points $x_k\in\mathcal S(\beta,L^2)$, defined for $k$ large, with $x_k/t_k\to cv$; since $x_k\to0$, we have $x_k\in X\cap U$ for $k$ large, and, setting $x_k=0$ for the remaining finitely many $k$ (recall that $0\in X\cap U$), we see that $\Omega_j\subset A_X$. The same holds for $g$.

We now prove by induction on $j\geq1$ the following statement $(\mathcal A_j)$: {\it if $j\leq\min\{r,r'\}$, $e_i=e'_i$ for $1\leq i\leq j$ and $m_i=m'_i$ for $1\leq i\leq j-1$, then: {\rm(i)} $j=r$ if and only if $j=r'$; {\rm(ii)} $m_j=m'_j$; {\rm(iii)} if $j<r$, then $\Phi(L_j)=L'_j$, $\Psi(L'_j)=L_j$, and $e_{j+1}=e'_{j+1}$.} The hypotheses of $(\mathcal A_1)$ hold by Step 2.

\smallskip
\noindent{\it Proof of {\rm(i)}.} Assume that $j=r$ and $j<r'$. Since $e_j=e'_j$, we have $\ell_j=\ell'_j$. Choose $\beta,\beta'$ with $\ell_j<\beta'<\beta<\gamma'_{j+1}$. Since $L'_j\neq\{0\}$, the set $\Omega'_j$ is nonempty, and, by Proposition \ref{prop:scales}(c) for $g$, there are $y_k\in\mathcal S'(\beta,L^2)$ with $y_k\to 0$ and $y_k\neq0$. By \eqref{eq:transfer}, $\varphi^{-1}(y_k)\in\mathcal S(\beta',1)$ for $k$ large, and $\varphi^{-1}(y_k)\to0$. Since $\beta'>\ell_r$, this contradicts Proposition \ref{prop:scales}(a) for $f$. By symmetry, (i) holds.

\smallskip
\noindent{\it Proof of {\rm(iii)}.} Assume $j<r$; then $j<r'$ by (i). Choose $\beta,\beta'$ with $\ell_j<\beta'<\beta<\min\{\gamma_{j+1},\gamma'_{j+1}\}$. Let $u\in \Omega_j$, and let $x_k\in\mathcal S(\beta,L^2)$ ($k$ large) with $x_k/t_k\to u$. By \eqref{eq:transfer}, $y_k=\varphi(x_k)\in\mathcal S'(\beta',1)$ for $k$ large, and $y_k/t_k\to\Phi(u)$ by Lemma \ref{lemma:rescaling}(a). We have $y_k\to0$, since $x_k\to0$ and $\varphi$ is continuous with $\varphi(0)=0$; moreover, since $u\in A_X$ and $u\neq0$, Lemma \ref{lemma:rescaling}(c) gives $|\Phi(u)|\geq|u|/L>0$. By Proposition \ref{prop:scales}(a) for $g$ (with $\beta'>\ell_j=\ell'_j$), $\Phi(u)\in L'_j$. Hence $\Phi(\Omega_j)\subset L'_j$, and, by continuity and density, $\Phi(L_j)\subset L'_j$. In the same way, $\Psi(L'_j)\subset L_j$. By Lemma \ref{lemma:rescaling}(c), $\Psi\circ\Phi=id$ on $\Omega_j\subset A_X$ and $\Phi\circ\Psi=id$ on $\Omega'_j\subset A_Y$, hence, by continuity, on $L_j$ and on $L'_j$, respectively. Therefore $\Phi(L_j)=L'_j$ and $\Psi(L'_j)=L_j$.

Assume now that $e_{j+1}\neq e'_{j+1}$, say $e_{j+1}<e'_{j+1}$ (the other case is symmetric, exchanging the roles of $\varphi$ and $\varphi^{-1}$). Since $e_1=e'_1$ and $e_j=e'_j$, we have $\gamma_{j+1}<\gamma'_{j+1}$. Choose $\beta,\beta'$ with $\gamma_{j+1}<\beta'<\beta<\gamma'_{j+1}$. Let $u\in \Omega'_j$, and let $y_k\in\mathcal S'(\beta,L^2)$ ($k$ large) with $y_k/t_k\to u$ (Proposition \ref{prop:scales}(c) for $g$). By \eqref{eq:transfer}, $x_k=\varphi^{-1}(y_k)\in\mathcal S(\beta',1)$ for $k$ large, and $x_k/t_k\to\Psi(u)$, with $|\Psi(u)|\geq|u|/L>0$, by Lemma \ref{lemma:rescaling}(b),(c). By Proposition \ref{prop:scales}(b) for $f$ (with $\beta'>\gamma_{j+1}$), $\Psi(u)\in Z_j$. Hence $\Psi(\Omega'_j)\subset Z_j$ and, since $Z_j$ is closed, $L_j=\Psi(L'_j)\subset Z_j$, which contradicts the fact that $Z_j$ has empty interior in $L_j$. Thus $e_{j+1}=e'_{j+1}$.

\smallskip
\noindent{\it Proof of {\rm(ii)}.} If $j=r$, then $j=r'$ by (i), and $m_j=n-n_{j-1}=n-n'_{j-1}=m'_j$, since $m_i=m'_i$ for $i<j$. If $j<r$, then, by (iii), $\Phi$ restricts to a homeomorphism from $L_j\cong\C^{n-n_j}$ onto $L'_j\cong\C^{n-n'_j}$, so, by the invariance of the dimension, $n_j=n'_j$, and thus $m_j=n_j-n_{j-1}=n'_j-n'_{j-1}=m'_j$.

\smallskip
\noindent{\it Conclusion.} By $(\mathcal A_1),(\mathcal A_2),\dots$, as long as $j<r$, the hypotheses of $(\mathcal A_{j+1})$ hold. Applying $(\mathcal A_r)$, we get $r=r'$, $e_j=e'_j$ and $m_j=m'_j$ for all $j$, i.e., $Exp(f)=Exp(g)$.
\end{proof}

\section{Consequences}\label{section:consequences}

\begin{corollary}\label{cor:weights}
Let $f$ and $g$ be Brieskorn-Pham polynomials on $\C^n$, $n\geq2$, such that $V(f)$ is singular at $0$, and let $w_1\geq\cdots\geq w_n$ and $w'_1\geq\cdots\geq w'_n$ be their weights. If the germs $(V(f),0)$ and $(V(g),0)$ are bi-Lipschitz homeomorphic, then $w_i=w'_i$ for all $i$.
\end{corollary}
\begin{proof}
Write $f=z_1^{a_1}+\cdots+z_n^{a_n}$ and $g=z_1^{b_1}+\cdots+z_n^{b_n}$ with $a_1\leq\cdots\leq a_n$ and $b_1\leq\cdots\leq b_n$, so that $w_i=1/a_i$ and $w'_i=1/b_i$. Since $V(f)$ is singular at $0$, $a_1\geq 2$, and, by Corollary \ref{cor:sing_to_sing}, $V(g)$ is singular at $0$, so $b_1\geq2$. By Theorem \ref{thm:main},  $a_i=b_i$ for all $i$.
\end{proof}

\begin{corollary}\label{cor:equivalences}
Let $f$ and $g$ be Brieskorn-Pham polynomials on $\C^n$, $n\geq 2$, with all exponents $\geq 2$. The following conditions are equivalent:
\begin{enumerate}[label=(\alph*)]
\item the germs $(V(f),0)$ and $(V(g),0)$ are bi-Lipschitz homeomorphic;
\item there is a bi-Lipschitz homeomorphism $\varphi\colon(\C^n,0)\to(\C^n,0)$ with $\varphi(V(f))=V(g)$;
\item there is a homeomorphism $\varphi\colon(\C^n,0)\to(\C^n,0)$ with $\varphi(V(f))=V(g)$;
\item $g$ is obtained from $f$ by a permutation of the variables.
\end{enumerate}
\end{corollary}
\begin{proof}
If (d) holds, the corresponding permutation of the coordinates is a linear isometry of $\C^n$ which maps $V(f)$ onto $V(g)$, so (b) holds. Clearly, (b) implies (a) and (c). By Theorem \ref{thm:main}, (a) implies $Exp(f)=Exp(g)$, i.e., (d). By the theorem of Yoshinaga and Suzuki \cite{YoshinagaS:1978}, (c) implies (d).
\end{proof}

In particular, under the hypotheses of Corollary \ref{cor:equivalences}, the bi-Lipschitz type of $(V(f),0)$ determines the embedded topological type of $V(f)$ at $0$ and all the invariants which are determined by the exponents, such as the Milnor number $\mu(f)=\prod_{i=1}^n(a_i-1)$ and the eigenvalues of the monodromy, which are the products $\exp\big(2\pi\sqrt{-1}\,\sum_i j_i/a_i\big)$, $1\leq j_i\leq a_i-1$ \cite{Pham:1965, Milnor:1968, MilnorO:1970}.

\begin{remark}\label{rem:homeo}
(a) Theorem \ref{thm:main} is false for homeomorphisms $(V(f),0)\to(V(g),0)$: the curves $V(x^2+y^3)$ and $V(x^3+y^4)$ are homeomorphic (both are homeomorphic to $(\C,0)$), while $Exp(x^2+y^3)=\{(2,1),(3,1)\}\neq\{(3,1),(4,1)\}=Exp(x^3+y^4)$.

(b) In the proof of Theorem \ref{thm:main}, the tangent cone with its relative multiplicities is only used to recover the first pair $(e_1,m_1)$. For $m_1=1$, the classes used in the proof are classes in $\widetilde H_0$: close to a point of $V(f)$ near $L_1$, the hypersurface $V(f)=\{z_1^{e_1}=-Q(z'')\}$ consists of $e_1$ sheets at mutual distance comparable to $|Q(z'')|^{1/e_1}$, and Proposition \ref{prop:scales} measures this distance. For $m_1\geq 2$, the classes come from the vanishing cycles of $P=in(f)$, which have size comparable to $|Q(z'')|^{1/e_1}$ in the slice $\{z''={\rm const}\}$.

(c) For $n\geq3$, we do not know whether the weights of an arbitrary weighted homogeneous polynomial on $\C^n$ with an isolated singularity are determined by the bi-Lipschitz type of the germ of its zero set (for $n=2$, by \cite{F}, this reduces to the embedded topological invariance of the weights of weighted homogeneous plane curve singularities). The proof of Theorem \ref{thm:main} uses in an essential way the fact that the variables of a Brieskorn-Pham polynomial are separated.
\end{remark}


\bigskip
\noindent {\bf AI disclosure.}
During the preparation of the article, the authors used the AI assistant Claude to refine arguments, locate references, and draft and revise the manuscript. All AI-generated suggestions were independently verified by the authors, who take full responsibility for the content and accuracy of the final manuscript.

\end{document}